\RequirePackage{fix-cm}
\PassOptionsToClass{envcountsame}{svjour3}
\documentclass[smallextended]{svjour3}

\smartqed
\usepackage{amsmath,amssymb}
\usepackage{enumitem}
\usepackage[hidelinks]{hyperref}
\hypersetup{pdftitle={On local minimizers of the gap penalty for generalized bilevel programs},pdfauthor={El Mostafa Kalmoun}}
\newcommand{\R}{\mathbb{R}}

\makeatletter\def\makeheadbox{}\makeatother

\begin{document}

\title{On local minimizers of the gap penalty for generalized bilevel programs}
\titlerunning{On local minimizers of the gap penalty}
\author{El Mostafa Kalmoun}
\institute{El Mostafa Kalmoun \at
Al Akhawayn University in Ifrane, Ifrane, Morocco \\
Corresponding author. \email{E.Kalmoun@aui.ma} \\
ORCID: \href{https://orcid.org/0000-0002-1434-2541}{0000-0002-1434-2541}}

\date{}
\maketitle

\begin{abstract}
Under suitable stability assumptions, the gap function of a lower-level variational inequality provides an exact penalty for global solutions of a generalized bilevel program. The penalized problem can be nonconvex, so it is important to know whether its local minimizers also solve the original problem locally. We study which gap penalties have this property, and from which penalty parameter. Simple examples with a strongly monotone lower level show that a parameter that is exact for global solutions need not be sufficient, contrary to a statement in the literature. For every sufficiently large parameter, the penalized problem can have infeasible strict local minimizers, and these can tend to a strict local maximizer of the bilevel program. We then assume a global error bound for the gap and give a penalty parameter for which the two problems have the same local minimizers. If the operator is affine in the lower-level variable, the usual error-bound estimate for global exactness suffices. For nonlinear operators, a factor that depends on the ratio of the Lipschitz and strong monotonicity constants is necessary in general, and we determine the best such factor for operators with symmetric Jacobian. Finally, we show that the square root of the gap needs no additional stability assumption. Above an explicit and sharp threshold, the corresponding penalized problem has the same local and global minimizers as the bilevel program.
\end{abstract}

\section{Introduction}

A generalized bilevel program consists of minimizing a function $f(\boldsymbol{x},\boldsymbol{y})$ over $\boldsymbol{x}\in X$, where $\boldsymbol{y}$ solves a variational inequality on a set $Y$ that is parametrized by $\boldsymbol{x}$. Marcotte and Zhu \cite{MarcotteZhu1996} penalized the lower level by its gap function $G$, which is nonnegative on $X\times Y$ and vanishes exactly at the feasible points. The penalized problem is then
\[
\min_{(\boldsymbol{x},\boldsymbol{y})\in X\times Y}\ f(\boldsymbol{x},\boldsymbol{y})+\mu\,G(\boldsymbol{x},\boldsymbol{y}),\qquad \mu>0 .
\]
Under a stability condition on the lower level, they showed that this penalty is exact for global solutions when $\mu$ is large enough. However, the penalized problem can be nonconvex, and algorithms then usually return local solutions at best. Related questions about local solutions of penalized and approximate bilevel problems arise in the analysis of penalty-based gradient methods \cite{ShenXiaoChen}. The practical value of the penalty therefore depends on the following question: does a parameter that is exact for global solutions also give the same local minimizers?

Corollary~1 of \cite{MarcotteZhu1996} answers this question in the affirmative: it asserts the equivalence of local minimizers for every $\mu\ge\mu^*$, where $\mu^*$ is the parameter of the global theorem. However, its proof applies a descent estimate outside the neighbourhood in which this estimate was established. We show that the answer is negative in general, and we determine which penalty parameters are sufficient for the gap function and for its square root.

For exact penalties in general, it is known that infeasible local minimizers can occur. For mathematical programs with equilibrium constraints and penalties given by roots of a residual, Luo, Pang, Ralph and Wu \cite[pp.~28, 34]{LuoPangRalphWu1996} noted that the penalized problem may have additional local minimizers, and they asked for a simple condition under which the two sets of local minimizers coincide. Scholtes and St\"ohr \cite[p.~622]{ScholtesStohr1999} gave a one-dimensional example with an oscillating penalty term. They also observed that, for a Lipschitz objective and a sufficiently large parameter, such minimizers are excluded if the penalty term decreases at a uniform rate at every infeasible point. Dolgopolik \cite[Prop.~4.1]{Dolgopolik2016} proved a general result of this kind for inf-stationary points. As for the gap penalty, Ye, Zhu and Zhu \cite[Prop.~2.2, Thm.~2.6]{YeZhuZhu1997} fixed a local solution and compared it with minimizers of the penalized problem over a neighbourhood of that solution, under partial calmness or an error bound. When the gap is locally Lipschitz, partial calmness at a local solution is equivalent to local exactness of the gap penalty at that solution \cite[Thm.~3.1]{JNVA}. These results do not say whether infeasible local minimizers occur elsewhere for the gap penalty, nor how large $\mu$ must be to exclude them. The same holds for the square root of the gap, for which Ye, Zhu and Zhu proved an error bound without any stability assumption \cite[Prop.~3.12]{YeZhuZhu1997}.

Our first contribution is to show that such minimizers do occur, with polynomial data and a strongly monotone lower level. In Example~\ref{ex:one}, the penalty is exact for global solutions for every $\mu>1/2$. For the same parameters, the penalized problem has an infeasible strict local minimizer, and one of the local minimizers of the bilevel program is lost. With a slightly different objective (Example~\ref{ex:max}), the infeasible minimizers tend to a strict local maximizer of the bilevel program as $\mu\to\infty$. In these two examples, geometric stability fails at the upper-level point where the infeasible minimizers are located. This degeneracy is not the only cause, however. In Example~\ref{ex:two} the lower level is stable at every upper-level decision, and a parameter that is exact for global solutions can still be too small for local minimizers.

Our second contribution is to determine which parameters are sufficient when the gap function satisfies a global error bound with constant $\eta$, which is the case if the lower level is stable at every $\boldsymbol{x}\in X$. Let $\beta$ be a bound on the gradient of $f$ with respect to $\boldsymbol{y}$, and let $\kappa\ge1$ be the ratio of the Lipschitz and strong monotonicity constants of the lower-level operator. Every $\mu>\beta/\eta$ is then exact for global solutions, although smaller parameters can be exact as well. For local minimizers, the answer depends on the operator (Theorem~\ref{thm:repair}). If it is affine in $\boldsymbol{y}$, every $\mu>0$ with $\mu\ge\beta/\eta$ is sufficient, and this bound is sharp. In general, $\mu\ge(\kappa+\sqrt{\kappa^2-1})\beta/\eta$ is sufficient, and the factor can be reduced to $\kappa$ if the Jacobian of the operator with respect to $\boldsymbol{y}$ is symmetric. Example~\ref{ex:three} shows that $\kappa$ is then the best possible factor. Consequently, no fixed multiple of $\beta/\eta$ is sufficient for all nonlinear operators. Above the same thresholds, the two problems also have the same stationary points (Corollary~\ref{cor:stationary}). The proof combines the Newton descent estimate of Marcotte and Dussault \cite{MarcotteDussault1987} with a new bound on the length of the Newton step.

Finally, we show that both the error bound and the factor become unnecessary if $G$ is replaced by $\sqrt G$. If $\nu$ denotes the strong monotonicity constant, then for every $\mu>\beta/\sqrt\nu$ the function $f+\mu\sqrt G$ has the same local and the same global minimizers on $X\times Y$ as the bilevel program (Theorem~\ref{thm:root}). The threshold is sharp, and it applies to all our counterexamples for the gap function. The price is that $\sqrt G$ is in general not Lipschitz near feasible points.

The examples also affect other statements of \cite{MarcotteZhu1996}, namely Corollaries~3 and~5 and the use of the optimality conditions in their Section~6 at arbitrary local solutions (Remark~\ref{rem:others}). In addition, their global theorem can fail for a prescribed solution when the bilevel program has several global solutions (Remark~\ref{rem:global}).

The paper is organized as follows. In Section~\ref{sec:setting}, we recall the setting of \cite{MarcotteZhu1996}. Section~\ref{sec:counter} contains the counterexamples. Section~\ref{sec:repair} gives the corrected statement for the gap function, and Section~\ref{sec:nonlinear} shows that the factor $\kappa$ cannot be avoided. Section~\ref{sec:root} is devoted to the square root of the gap.

\section{The setting of Marcotte and Zhu}\label{sec:setting}

Let $X\subset\R^{n_1}$ be nonempty, convex and compact, and let $Y=\{\boldsymbol{y}\in\R^{n_2}:\boldsymbol{B}\boldsymbol{y}\le \boldsymbol{b}\}$ be a nonempty bounded polyhedron, where $\boldsymbol{B}$ is an $m\times n_2$ matrix and $\boldsymbol{b}\in\R^m$. Let $f$ and $F$ be continuously differentiable on an open set that contains $X\times Y$, with values in $\R$ and $\R^{n_2}$. We assume that there are $\nu>0$ and $L\ge\nu$ such that, for all $\boldsymbol{x}\in X$ and $\boldsymbol{y}_1,\boldsymbol{y}_2\in Y$,
\begin{equation}\label{eq:mono}
\begin{aligned}
\langle F(\boldsymbol{x},\boldsymbol{y}_1)-F(\boldsymbol{x},\boldsymbol{y}_2),\boldsymbol{y}_1-\boldsymbol{y}_2\rangle&\ge\nu\|\boldsymbol{y}_1-\boldsymbol{y}_2\|^2,\\
\|F(\boldsymbol{x},\boldsymbol{y}_1)-F(\boldsymbol{x},\boldsymbol{y}_2)\|&\le L\|\boldsymbol{y}_1-\boldsymbol{y}_2\| .
\end{aligned}
\end{equation}
In \cite{MarcotteZhu1996}, $F$ is Lipschitz on $X\times Y$ and $\nabla_{\boldsymbol{y}}F$ is Lipschitz in $\boldsymbol{y}$. The second property is a standing assumption in \cite[Sect.~4]{MarcotteZhu1996}. It holds in all our examples, and our results do not need it. (In formula (23) of \cite{MarcotteZhu1996} for strong monotonicity, $\nabla_{\boldsymbol{y}}F$ is printed in place of $F$. The mapping $F(x,y)=2y$ in their own Example~2 does not satisfy the formula as printed. We follow the text that precedes it.) For $\boldsymbol{x}\in X$ let $\boldsymbol{y}(\boldsymbol{x})\in Y$ be the unique solution of the lower-level problem
\[
\langle F(\boldsymbol{x},\boldsymbol{y}(\boldsymbol{x})),\boldsymbol{y}(\boldsymbol{x})-\boldsymbol{z}\rangle\le0\qquad\forall \boldsymbol{z}\in Y .
\]
The bilevel program and the problem penalized by the gap function $G$ are
\begin{align}
&\min\ f(\boldsymbol{x},\boldsymbol{y})\quad\text{subject to } \boldsymbol{x}\in X,\ \boldsymbol{y}=\boldsymbol{y}(\boldsymbol{x}),\tag{P}\label{eq:P}\\
&\min\ \Phi_\mu(\boldsymbol{x},\boldsymbol{y})=f(\boldsymbol{x},\boldsymbol{y})+\mu\,G(\boldsymbol{x},\boldsymbol{y})\quad\text{subject to }(\boldsymbol{x},\boldsymbol{y})\in X\times Y,\tag{P$_\mu$}\label{eq:Pmu}
\end{align}
where
\[
G(\boldsymbol{x},\boldsymbol{y})=\max_{\boldsymbol{z}\in Y}\langle F(\boldsymbol{x},\boldsymbol{y}),\boldsymbol{y}-\boldsymbol{z}\rangle .
\]
They are problems P3 and P5 in \cite{MarcotteZhu1996}. On $X\times Y$ one has $G\ge0$, and $G(\boldsymbol{x},\boldsymbol{y})=0$ if and only if $\boldsymbol{y}=\boldsymbol{y}(\boldsymbol{x})$. The lower-level problem is \emph{geometrically stable} at $\boldsymbol{x}$ if every $\boldsymbol{z}\in Y$ with $\langle F(\boldsymbol{x},\boldsymbol{y}(\boldsymbol{x})),\boldsymbol{y}(\boldsymbol{x})-\boldsymbol{z}\rangle=0$ belongs to the minimal face of $Y$ that contains $\boldsymbol{y}(\boldsymbol{x})$ \cite[Definition~1]{MarcotteZhu1996}.

Theorem~1 in \cite{MarcotteZhu1996} is stated for a pair $(\boldsymbol{x}^*,\boldsymbol{y}^*)\in X\times Y$ and assumes geometric stability for all $\boldsymbol{x}$ in a neighbourhood of $\boldsymbol{x}^*$. It asserts that there is a finite $\mu^*$ such that, for $\mu>\mu^*$, $(\boldsymbol{x}^*,\boldsymbol{y}^*)$ is a global solution of \eqref{eq:Pmu} if and only if it is a global solution of \eqref{eq:P}. In the proof, $(\boldsymbol{x}^*,\boldsymbol{y}^*)$ is a limit of global solutions of \eqref{eq:Pmu} as $\mu\to\infty$. If the global solution of \eqref{eq:P} is unique, it is such a limit. Marcotte and Zhu state in Corollary~1 that for $\mu\ge\mu^*$, every local minimizer of \eqref{eq:Pmu} is a local minimizer of \eqref{eq:P} and conversely.

The proof of Theorem~1 rests on Lemma~5 of \cite{MarcotteZhu1996}. It gives a constant $\gamma>0$ and a neighbourhood $N$ of $(\boldsymbol{x}^*,\boldsymbol{y}(\boldsymbol{x}^*))$ in $X\times Y$ such that the directional derivative of $G$ satisfies
\begin{equation}\label{eq:local}
G'((\boldsymbol{x},\boldsymbol{y});(0,\boldsymbol{y}(\boldsymbol{x})-\boldsymbol{y}))\le-\gamma\|\boldsymbol{y}(\boldsymbol{x})-\boldsymbol{y}\|\qquad\text{for }(\boldsymbol{x},\boldsymbol{y})\in N .
\end{equation}
Along the convergent subsequence used in that proof, the global solutions of \eqref{eq:Pmu} eventually lie in $N$. Inequality (34) combines \eqref{eq:local} with a bound on $\|\nabla_{\boldsymbol{y}}f\|$ and gives a strict descent direction at an infeasible point of the subsequence. The proof of Corollary~1 invokes the same estimate for arbitrary local minimizers of \eqref{eq:Pmu}, which may lie outside $N$. For the implication from \eqref{eq:P} to \eqref{eq:Pmu}, a comparison with nearby infeasible points is also needed, and none is given. Both implications can be recovered near $\boldsymbol{x}^*$, as we show after the proof of Theorem~\ref{thm:repair}. The question is what happens elsewhere.

\section{Counterexamples}\label{sec:counter}

\begin{example}\label{ex:one}
Let $X=[0,3]$, $Y=[0,1]$, $F(x,y)=y+(x-1)^2$ and \mbox{$f(x,y)=(x-1)^2(2-x)-y$}. We write $x=1+a$ with $a\in[-1,2]$, so that $f=a^2(1-a)-y$.

Since $F(x,0)\ge0$, $y(x)=0$ for every $x$. Hence, \eqref{eq:P} amounts to minimizing $a^2(1-a)$ over $[-1,2]$. Therefore, the local minimizers of \eqref{eq:P} are $(1,0)$, with value $0$, and $(3,0)$, with value $-4$, and $(3,0)$ is the unique global solution.
We also have $G(x,y)=y\,F(x,y)=y^2+a^2y$ because $F\ge0$ on $X\times Y$. 

Corollary~1 of \cite{MarcotteZhu1996} uses the parameter $\mu^*$ of Theorem~1, so we check the hypotheses under which that theorem provides $\mu^*$. The data are polynomial, so $F$ is Lipschitz on $X\times Y$. Moreover, $F$ is strongly monotone in $y$ with modulus $1$, uniformly in $x$, and $\nabla_yF$ is constant. For $x\ne1$ one has $F(x,0)>0$, so $F(x,0)z=0$ only for $z=0$, and the lower-level problem is geometrically stable. In particular, it is stable for all $x$ near $x^*=3$, as the theorem requires for the pair $(3,0)$. At $x=1$ stability fails, because $F(1,0)=0$. Condition \eqref{eq:mono} also holds, with $\nu=L=1$.

\emph{An infeasible local minimizer.} Let $\mu>\frac12$ and $\bar y=1/(2\mu)\in(0,1)$. For $|a|\le\frac12$ and $\bar y+b\in Y$,
\begin{equation}\label{eq:increment}
\Phi_\mu(1+a,\bar y+b)-\Phi_\mu(1,\bar y)=a^2(1-a)+\mu a^2(\bar y+b)+\mu b^2\ \ge\ \tfrac12a^2+\mu b^2,
\end{equation}
because the terms that are linear in $b$ cancel and $\bar y+b\ge0$. Hence $(1,1/(2\mu))$ is a strict local minimizer of \eqref{eq:Pmu}. However, it is infeasible for \eqref{eq:P}, since $G(1,1/(2\mu))=1/(4\mu^2)>0$.

\emph{A lost local minimizer.} The point $(1,0)$ is a local minimizer of \eqref{eq:P}, but 
\[\Phi_\mu(1,t)-\Phi_\mu(1,0)=-t+\mu t^2<0 \quad\text{for } 0<t<\min\{1,1/\mu\}. \]
It is therefore not a local minimizer of \eqref{eq:Pmu}, for any $\mu>0$.

Both implications in \cite[Cor.~1]{MarcotteZhu1996} thus fail for every $\mu>\frac12$, whatever the value of $\mu^*$.

Note that the failure concerns local minimizers only. For the same parameters $\mu>\frac12$, the penalty is exact for global solutions, because $(3,0)$ is the unique global minimizer of \eqref{eq:Pmu}. Indeed, let $\mu>\frac12$. If $\mu a^2\ge1$, then $\Phi_\mu(x,y)=a^2(1-a)+(\mu a^2-1)y+\mu y^2\ge a^2(1-a)+\mu y^2\ge-4$, with equality only at $(3,0)$. If $\mu a^2<1$, then $|a|<\mu^{-1/2}$, and minimization over $y\in\R$ gives
\[
\Phi_\mu(x,y)\ge a^2(1-a)-\frac{(1-\mu a^2)^2}{4\mu}\ge-|a|^3-\frac1{4\mu}>-2\sqrt2-\frac12>-4 .
\]
\end{example}

The infeasible minimizers of Example~\ref{ex:one} tend to $(1,0)$, which is a local minimizer of \eqref{eq:P}. The next example shows that even this can fail.

\begin{example}\label{ex:max}
Keep $X$, $Y$ and $F$ from Example~\ref{ex:one}, and let $f(x,y)=-\frac14(x-1)^2-y$. Now, the problem~\eqref{eq:P} amounts to minimizing $-\frac14a^2$ over $[-1,2]$. Its unique global solution is $(3,0)$, and $(1,0)$ is a strict local \emph{maximizer} of $f$ on the feasible set.

For $\mu>\frac12$ and $\bar y=1/(2\mu)$,
\[
\Phi_\mu(1+a,\bar y+b)-\Phi_\mu(1,\bar y)=a^2\bigl(\tfrac14+\mu b\bigr)+\mu b^2 ,
\]
which is positive for $(a,b)\ne(0,0)$ with $|b|<1/(4\mu)$. Hence $(1,1/(2\mu))$ is an infeasible strict local minimizer of \eqref{eq:Pmu} for every $\mu>\frac12$, and it tends to the strict local maximizer $(1,0)$ of the bilevel program as $\mu\to\infty$.

The penalty is again exact for global solutions: for $\mu>\frac14$, $(3,0)$ is the unique global minimizer of \eqref{eq:Pmu}. Indeed, $\Phi_\mu\ge-\frac14a^2+\mu y^2\ge-1$ if $\mu a^2\ge1$, with equality only at $(3,0)$, and if $\mu a^2<1$, then
\[
\Phi_\mu(x,y)\ge-\frac{a^2}4-\frac{(1-\mu a^2)^2}{4\mu}\ge-\frac{a^2}4-\frac{1-\mu a^2}{4\mu}=-\frac1{4\mu}>-1 .
\]
\end{example}

\begin{remark}\label{rem:others}
Example~\ref{ex:one} has consequences for other statements of \cite{MarcotteZhu1996}.
\begin{enumerate}[label=(\roman*),leftmargin=*]
\item Corollary~3 of \cite{MarcotteZhu1996} extends the equivalence to the problem obtained from \eqref{eq:Pmu} by linear programming duality,
\[
\begin{aligned}
&\min\ f(\boldsymbol{x},\boldsymbol{y})+\mu\bigl(\langle F(\boldsymbol{x},\boldsymbol{y}),\boldsymbol{y}\rangle+\boldsymbol{b}^\top\boldsymbol{\lambda}\bigr)\\
&\text{subject to } \boldsymbol{x}\in X,\ \boldsymbol{y}\in Y,\ \boldsymbol{\lambda}\ge0,\ F(\boldsymbol{x},\boldsymbol{y})+\boldsymbol{B}^\top\boldsymbol{\lambda}=0 .
\end{aligned}
\]
Write $Y=\{y:-y\le0,\ y\le1\}$ in Example~\ref{ex:one}. The feasible multipliers are $\boldsymbol{\lambda}=(F(x,y)+s,\,s)$ with $s\ge0$, and the objective equals $\Phi_\mu(x,y)+\mu s$. Hence $(1,1/(2\mu))$ with the multiplier for $s=0$ is a strict local minimizer of this problem and infeasible for \eqref{eq:P}. At $(1,0)$, a multiplier with $s>0$ admits descent by a decrease of $s$, and the one with $s=0$ admits descent along $(x,y,\boldsymbol{\lambda})=(1,t,(t,0))$ for small $t>0$. Both implications between this problem and \eqref{eq:P} therefore fail.
\item Theorem~2 of \cite{MarcotteZhu1996} treats lower-level sets $\{\boldsymbol{y}:\boldsymbol{A}\boldsymbol{x}+\boldsymbol{B}\boldsymbol{y}\le \boldsymbol{d}\}$. It assumes linear independence of the gradients of the binding lower-level constraints and strict complementarity at $(\boldsymbol{x}^*,\boldsymbol{y}^*)$, and Corollary~5 states the equivalence for local minimizers. Example~\ref{ex:one} is of this form with $\boldsymbol{A}=0$. At the unique global solution $(3,0)$ the only binding constraint is $-y\le0$, with multiplier $F(3,0)=4>0$. The two problems coincide with \eqref{eq:P} and \eqref{eq:Pmu}, so both implications fail if the regularity assumptions are imposed at the global solution alone. The same conclusion holds for the $x$-dependent set $Y(x)=[0,1+x]$. The lower-level solution and the gap do not change, the global lower bounds in Example~\ref{ex:one} hold for all $y\ge0$, and the points used in the local comparisons remain feasible.
\item Section~6 of \cite{MarcotteZhu1996} derives necessary optimality conditions for solutions of \eqref{eq:P} from the penalized problem, for large $\mu$. With respect to $\boldsymbol{y}$ they read $0\in\nabla_{\boldsymbol{y}}f(\bar{\boldsymbol{x}},\bar{\boldsymbol{y}})+\mu\,\partial_{\boldsymbol{y}}G(\bar{\boldsymbol{x}},\bar{\boldsymbol{y}})+\boldsymbol{B}^\top \boldsymbol{w}$ with some $\boldsymbol{w}\ge0$ that is complementary to the constraints of $Y$, where $\partial_{\boldsymbol{y}}G$ is the Clarke subdifferential of $G$, extended by the same maximum to a neighbourhood of $X\times Y$. At the local solution $(1,0)$ of Example~\ref{ex:one} one has $\nabla_yf=-1$, $\partial_yG(1,0)=[-1,0]$ and $\boldsymbol{B}^\top \boldsymbol{w}\le0$, so the inclusion fails for every $\mu>0$. Thus regularity at the global solution alone does not justify these necessary conditions at an arbitrary local solution.
\end{enumerate}
\end{remark}

\begin{remark}\label{rem:global}
When \eqref{eq:P} has several global solutions, geometric stability near a prescribed global solution need not make that solution a global minimizer of the penalized problem. The following example shows this. Let \mbox{$f(x,y)=(x-1)^2(3-x)-y$} in Example~\ref{ex:one}. Then $(1,0)$ and $(3,0)$ are the global solutions of \eqref{eq:P}, both with value $0$, and the lower-level problem is geometrically stable near $x=3$. However, $\Phi_\mu(1,t)=-t+\mu t^2<0=\Phi_\mu(3,0)$ for small $t>0$, so $(3,0)$ is not a global solution of \eqref{eq:Pmu} for any $\mu>0$. Under the same reading, the example also contradicts Corollary~2 and Theorem~2 of \cite{MarcotteZhu1996}, by the arguments of Remark~\ref{rem:others}(i) and~(ii). The argument of Theorem~1 requires stability near the upper-level component of a limit of global solutions of \eqref{eq:Pmu} as $\mu\to\infty$. Every such limit is a global solution of \eqref{eq:P} \cite[Prop.~1]{MarcotteZhu1996}. Indeed, if $f^*$ is the optimal value of \eqref{eq:P} and $(\boldsymbol{x}_k,\boldsymbol{y}_k)$ is a global solution for $\mu_k\to\infty$, then $f(\boldsymbol{x}_k,\boldsymbol{y}_k)\le f^*$ and $0\le G(\boldsymbol{x}_k,\boldsymbol{y}_k)\le(f^*-\min_{X\times Y}f)/\mu_k$. If geometric stability is assumed near every global solution of \eqref{eq:P}, then it holds near the upper-level component of any such limit, as required by the proof of Theorem~1.
\end{remark}

In the examples above the stability condition fails at $x=1$, where the infeasible minimizers are located. In the next example it holds at every $x\in X$.

\begin{example}\label{ex:two}
Replace $F$ in Example~\ref{ex:one} by $F(x,y)=y+\varepsilon+(x-1)^2$ with $0<\varepsilon<2$. Now $F(x,0)\ge\varepsilon>0$, so we still have $y(x)=0$, but the lower-level problem is geometrically stable for every $x\in X$. 

The hypotheses of Corollary~5 of \cite{MarcotteZhu1996} also hold at every $x$.
Here \mbox{$G(x,y)=y^2+(\varepsilon+a^2)y$} is at least the gap function of Example~\ref{ex:one}, with equality for $y=0$, so $(3,0)$ is again the unique global minimizer of \eqref{eq:Pmu} for $\mu>\frac12$. 

For $\frac12<\mu<1/\varepsilon$, put $\bar y=(1-\mu\varepsilon)/(2\mu)\in(0,1)$. The linear terms in $b$ cancel again, and \eqref{eq:increment} holds with this $\bar y$. Hence $(1,\bar y)$ is an infeasible strict local minimizer of \eqref{eq:Pmu}. Moreover 
\[\Phi_\mu(1,t)-\Phi_\mu(1,0)=-(1-\mu\varepsilon)t+\mu t^2<0 \quad \text{for small } t>0,\] 
so the local minimizer $(1,0)$ of \eqref{eq:P} is not a local minimizer of \eqref{eq:Pmu}. Both implications therefore fail for $\frac12<\mu<1/\varepsilon$, although global exactness holds for all these parameters. The proof of \cite[Theorem~1]{MarcotteZhu1996} allows every \mbox{$\mu^*>\frac12$} here, if the penalty sequence in that proof starts at $\mu^*$: near $(3,0)$ inequality \eqref{eq:local} holds with $\gamma=2$, $|\nabla_yf|=1$, and all global solutions of \eqref{eq:Pmu} equal $(3,0)$ for $\mu>\frac12$.

For $\mu\ge1/\varepsilon$, $\partial_y\Phi_\mu(x,y)=-1+\mu(2y+\varepsilon+a^2)>0$ when $y>0$. Every local minimizer then has $y=0$, and \eqref{eq:P} and \eqref{eq:Pmu} have the same local minimizers. As $\varepsilon\downarrow0$, the bound $\frac12$ for global exactness is unchanged, whereas the threshold $1/\varepsilon$ for local minimizers is unbounded.
\end{example}

\section{A corrected statement}\label{sec:repair}

We replace the local estimate \eqref{eq:local} by a global error bound for the gap and use a descent estimate along the Newton direction. The latter is due to Marcotte and Dussault \cite[Sect.~2]{MarcotteDussault1987} and is restated in \cite[Lemma~4]{MarcotteZhu1996}. Under strong monotonicity, their calculation also gives the quadratic term in Lemma~\ref{lem:newton} below. We add a bound on the length of the Newton step that holds on all of $X\times Y$. Put $\beta=\max_{X\times Y}\|\nabla_{\boldsymbol{y}}f\|$, and suppose that there is $\eta>0$ with
\begin{equation}\label{eq:H}
G(\boldsymbol{x},\boldsymbol{y})\ge\eta\,\|\boldsymbol{y}-\boldsymbol{y}(\boldsymbol{x})\|\qquad\text{for all }(\boldsymbol{x},\boldsymbol{y})\in X\times Y .
\end{equation}
If the lower-level problem is geometrically stable at every $\boldsymbol{x}\in X$, then \eqref{eq:H} holds, by the next lemma and the compactness of $X$. For a fixed variational inequality, it is the lower bound in \cite[Prop.~4]{MarcotteDussault1989}. With a constant that is uniform near $\boldsymbol{x}_0$, it is stated in \cite[Lemma~3]{MarcotteZhu1996}, where the uniformity is attributed to the analysis in \cite{MarcotteDussault1989} without details. We give a direct proof, which uses stability only at $\boldsymbol{x}_0$. It relies on the inequality
\begin{equation}\label{eq:quad}
\begin{aligned}
G(\boldsymbol{x},\boldsymbol{y})&\ge\langle F(\boldsymbol{x},\boldsymbol{y}),\boldsymbol{y}-\boldsymbol{y}(\boldsymbol{x})\rangle\\
&\ge\langle F(\boldsymbol{x},\boldsymbol{y}(\boldsymbol{x})),\boldsymbol{y}-\boldsymbol{y}(\boldsymbol{x})\rangle+\nu\|\boldsymbol{y}-\boldsymbol{y}(\boldsymbol{x})\|^2\\
&\ge\nu\|\boldsymbol{y}-\boldsymbol{y}(\boldsymbol{x})\|^2 ,
\end{aligned}
\end{equation}
which follows from \eqref{eq:mono} and the lower-level problem.

\begin{lemma}\label{lem:error}
Let \eqref{eq:mono} hold, and let the lower-level problem be geometrically stable at $\boldsymbol{x}_0\in X$. Then there are a relatively open neighbourhood $U$ of $\boldsymbol{x}_0$ in $X$ and a constant $\eta>0$ such that 
\[G(\boldsymbol{x},\boldsymbol{y})\ge\eta\|\boldsymbol{y}-\boldsymbol{y}(\boldsymbol{x})\| \quad\text{for all }(\boldsymbol{x},\boldsymbol{y})\in U\times Y.
\]
\end{lemma}

\begin{proof}
The map $\boldsymbol{y}(\cdot)$ is continuous, because $Y$ is compact, $F$ is continuous and the lower-level solution is unique. Let $T$ be the minimal face of $Y$ that contains $\boldsymbol{y}_0=\boldsymbol{y}(\boldsymbol{x}_0)$. Then $\boldsymbol{y}_0$ is in the relative interior of $T$, and by stability $T$ is the set of minimizers of $\langle F(\boldsymbol{x}_0,\boldsymbol{y}_0),\cdot\rangle$ over $Y$.

Suppose that the claim is false. Then there are $\boldsymbol{x}_k\to \boldsymbol{x}_0$ in $X$ and $\boldsymbol{y}_k\in Y$ such that, with $\hat{\boldsymbol{y}}_k=\boldsymbol{y}(\boldsymbol{x}_k)$ and $s_k=\|\boldsymbol{y}_k-\hat{\boldsymbol{y}}_k\|>0$, one has \mbox{$G(\boldsymbol{x}_k,\boldsymbol{y}_k)<s_k/k$}. By \eqref{eq:quad}, $s_k\to0$, so $\hat{\boldsymbol{y}}_k\to \boldsymbol{y}_0$ and $\boldsymbol{y}_k\to \boldsymbol{y}_0$. The point $\hat{\boldsymbol{y}}_k$ minimizes $\langle F(\boldsymbol{x}_k,\hat{\boldsymbol{y}}_k),\cdot\rangle$ over $Y$. For large $k$ the minimizers of this linear function belong to $T$, because $Y$ has finitely many vertices and $F(\boldsymbol{x}_k,\hat{\boldsymbol{y}}_k)\to F(\boldsymbol{x}_0,\boldsymbol{y}_0)$. Hence $\hat{\boldsymbol{y}}_k$ is in the relative interior of $T$ for large $k$, and $\langle F(\boldsymbol{x}_k,\hat{\boldsymbol{y}}_k),\cdot\rangle$ is constant on $T$.

Pass to a subsequence with $\boldsymbol{d}_k=(\boldsymbol{y}_k-\hat{\boldsymbol{y}}_k)/s_k\to \boldsymbol{d}$. The constraints of $Y$ that are active at $\boldsymbol{y}_0$ are active on $T$, hence at $\hat{\boldsymbol{y}}_k$, so $\boldsymbol{y}_0+t\boldsymbol{d}\in Y$ for small $t>0$. By \eqref{eq:quad}, \[0\le\langle F(\boldsymbol{x}_k,\hat{\boldsymbol{y}}_k),\boldsymbol{d}_k\rangle\le G(\boldsymbol{x}_k,\boldsymbol{y}_k)/s_k<1/k,\] and therefore $\langle F(\boldsymbol{x}_0,\boldsymbol{y}_0),\boldsymbol{d}\rangle=0$. It follows that $\boldsymbol{y}_0+t\boldsymbol{d}\in T$, so $\boldsymbol{d}$ is parallel to the affine hull of $T$. Consequently there is $\varepsilon>0$ with $\hat{\boldsymbol{y}}_k-\varepsilon \boldsymbol{d}\in T$ for large $k$, and $\langle F(\boldsymbol{x}_k,\hat{\boldsymbol{y}}_k),\boldsymbol{d}\rangle=0$. We take $\boldsymbol{z}=\hat{\boldsymbol{y}}_k-\varepsilon \boldsymbol{d}$ in the definition of $G$ and use $\langle F(\boldsymbol{x}_k,\boldsymbol{y}_k),\boldsymbol{y}_k-\hat{\boldsymbol{y}}_k\rangle\ge0$ and \eqref{eq:mono}:
\[
G(\boldsymbol{x}_k,\boldsymbol{y}_k)\ge\varepsilon\langle F(\boldsymbol{x}_k,\boldsymbol{y}_k)-F(\boldsymbol{x}_k,\hat{\boldsymbol{y}}_k),\boldsymbol{d}\rangle\ge\varepsilon s_k\bigl(\nu-L\|\boldsymbol{d}-\boldsymbol{d}_k\|\bigr).
\]
Hence $\liminf_kG(\boldsymbol{x}_k,\boldsymbol{y}_k)/s_k\ge\varepsilon\nu>0$, a contradiction.
\end{proof}

To bound the length of the Newton step, set
\[
\kappa=\frac L\nu,\qquad \rho=\kappa+\sqrt{\kappa^2-1} .
\]

\begin{lemma}\label{lem:newton}
Let $(\boldsymbol{x},\boldsymbol{y})\in X\times Y$ and $\boldsymbol{M}=\nabla_{\boldsymbol{y}}F(\boldsymbol{x},\boldsymbol{y})$. There is a unique $\boldsymbol{w}\in Y$ with
\begin{equation}\label{eq:lin}
\langle F(\boldsymbol{x},\boldsymbol{y})+\boldsymbol{M}(\boldsymbol{w}-\boldsymbol{y}),\boldsymbol{w}-\boldsymbol{z}\rangle\le0\qquad\forall \boldsymbol{z}\in Y,
\end{equation}
and
\[
G'((\boldsymbol{x},\boldsymbol{y});(0,\boldsymbol{w}-\boldsymbol{y}))\le-G(\boldsymbol{x},\boldsymbol{y})-\nu\|\boldsymbol{w}-\boldsymbol{y}\|^2,\qquad \|\boldsymbol{w}-\boldsymbol{y}\|\le\rho\,\|\boldsymbol{y}-\boldsymbol{y}(\boldsymbol{x})\| .
\]
If $\nabla_{\boldsymbol{y}}F(\boldsymbol{x},\cdot)$ is symmetric on $Y$, then $\rho$ can be replaced by $\kappa$. If $F(\boldsymbol{x},\cdot)$ is affine, then $\boldsymbol{w}=\boldsymbol{y}(\boldsymbol{x})$.
\end{lemma}

\begin{proof}
Let $V$ be the linear space parallel to the affine hull of $Y$. By \eqref{eq:mono}, $\langle \boldsymbol{M}\boldsymbol{d},\boldsymbol{d}\rangle\ge\nu\|\boldsymbol{d}\|^2$ and $\|\boldsymbol{M}\boldsymbol{d}\|\le L\|\boldsymbol{d}\|$ for $\boldsymbol{d}\in V$, first for $\boldsymbol{y}$ in the relative interior of $Y$ and then for all $\boldsymbol{y}\in Y$ by continuity. Hence \eqref{eq:lin} has a unique solution.

Put $Z(\boldsymbol{x},\boldsymbol{y})=\operatorname*{arg\,max}_{\boldsymbol{z}\in Y}\langle F(\boldsymbol{x},\boldsymbol{y}),\boldsymbol{y}-\boldsymbol{z}\rangle$. For $\boldsymbol{d}=\boldsymbol{w}-\boldsymbol{y}$, choose \mbox{$\boldsymbol{z}\in Z(\boldsymbol{x},\boldsymbol{y})$} that attains the maximum below. Since $\boldsymbol{y}-\boldsymbol{z}=\boldsymbol{w}-\boldsymbol{z}-\boldsymbol{d}$, Danskin's theorem and \eqref{eq:lin} give
\begin{align*}
G'((\boldsymbol{x},\boldsymbol{y});(0,\boldsymbol{d}))
&=\langle F(\boldsymbol{x},\boldsymbol{y}),\boldsymbol{d}\rangle+\max_{\boldsymbol{u}\in Z(\boldsymbol{x},\boldsymbol{y})}\langle \boldsymbol{M}\boldsymbol{d},\boldsymbol{y}-\boldsymbol{u}\rangle\\
&\le\langle F(\boldsymbol{x},\boldsymbol{y}),\boldsymbol{z}-\boldsymbol{y}\rangle-\nu\|\boldsymbol{d}\|^2=-G(\boldsymbol{x},\boldsymbol{y})-\nu\|\boldsymbol{d}\|^2 .
\end{align*}
For the length of the step, put
\[
\boldsymbol{y}^*=\boldsymbol{y}(\boldsymbol{x}),\qquad \boldsymbol{e}=\boldsymbol{y}-\boldsymbol{y}^*,\qquad \boldsymbol{v}=F(\boldsymbol{x},\boldsymbol{y})-F(\boldsymbol{x},\boldsymbol{y}^*),
\]
so that $\boldsymbol{w}-\boldsymbol{y}^*=\boldsymbol{d}+\boldsymbol{e}$. We take $\boldsymbol{z}=\boldsymbol{y}^*$ in \eqref{eq:lin} and $\boldsymbol{z}=\boldsymbol{w}$ in the lower-level problem, and add the two inequalities. This gives
\begin{equation}\label{eq:sum}
\langle \boldsymbol{v}+\boldsymbol{M}\boldsymbol{d},\boldsymbol{d}+\boldsymbol{e}\rangle\le0 .
\end{equation}
By \eqref{eq:mono}, $\langle\boldsymbol{v},\boldsymbol{e}\rangle\ge\nu\|\boldsymbol{e}\|^2$ and $\|\boldsymbol{v}\|\le L\|\boldsymbol{e}\|$. Therefore
\[
\nu\|\boldsymbol{d}\|^2-2L\|\boldsymbol{d}\|\,\|\boldsymbol{e}\|+\nu\|\boldsymbol{e}\|^2\le0 ,
\]
and $\|\boldsymbol{d}\|$ is at most $\|\boldsymbol{e}\|$ times the larger root $\rho$ of $s^2-2\kappa s+1$.

Suppose now that $\nabla_{\boldsymbol{y}}F(\boldsymbol{x},\cdot)$ is symmetric on $Y$. Then $\boldsymbol{v}=\boldsymbol{A}\boldsymbol{e}$, where $\boldsymbol{A}$ is the average of $\nabla_{\boldsymbol{y}}F(\boldsymbol{x},\cdot)$ over the segment from $\boldsymbol{y}^*$ to $\boldsymbol{y}$. With $\boldsymbol{u}=\boldsymbol{d}+\boldsymbol{e}$, \eqref{eq:sum} becomes $\langle\boldsymbol{M}\boldsymbol{u},\boldsymbol{u}\rangle\le\langle(\boldsymbol{M}-\boldsymbol{A})\boldsymbol{e},\boldsymbol{u}\rangle$. The quadratic forms of the symmetric matrices $\boldsymbol{M}$ and $\boldsymbol{A}$ lie between $\nu\|\cdot\|^2$ and $L\|\cdot\|^2$ on $V$, and $\boldsymbol{e},\boldsymbol{u}\in V$. Hence
\[
\nu\|\boldsymbol{u}\|^2\le(L-\nu)\|\boldsymbol{e}\|\,\|\boldsymbol{u}\|,\qquad
\|\boldsymbol{d}\|\le\|\boldsymbol{u}\|+\|\boldsymbol{e}\|\le\kappa\|\boldsymbol{e}\| .
\]
If $F(\boldsymbol{x},\cdot)$ is affine, \eqref{eq:lin} is the lower-level problem itself.
\end{proof}

The error bound and Newton descent estimate give the following penalty thresholds.

\begin{theorem}\label{thm:repair}
Let \eqref{eq:mono} and \eqref{eq:H} hold, and let $\mu>0$.
\begin{enumerate}[label=(\alph*),leftmargin=*]
\item If $\mu\ge\beta/\eta$, every local minimizer of \eqref{eq:P} is a local minimizer of \eqref{eq:Pmu}.
\item If $\mu\ge\rho\beta/\eta$, every local minimizer of \eqref{eq:Pmu} is feasible for \eqref{eq:P}, and \eqref{eq:P} and \eqref{eq:Pmu} have the same local and the same global minimizers.
\item\label{it:affine} If $F(\boldsymbol{x},\cdot)$ is affine for every $\boldsymbol{x}\in X$, the conclusions of (b) hold for \mbox{$\mu\ge\beta/\eta$}.
\item If $\nabla_{\boldsymbol{y}}F(\boldsymbol{x},\boldsymbol{y})$ is symmetric for all $(\boldsymbol{x},\boldsymbol{y})\in X\times Y$, they hold for $\mu\ge\kappa\beta/\eta$.
\end{enumerate}
\end{theorem}

\begin{proof}
For all $(\boldsymbol{x},\boldsymbol{y})\in X\times Y$, the mean value theorem on the segment from $\boldsymbol{y}$ to $\boldsymbol{y}(\boldsymbol{x})$ and \eqref{eq:H} give
\begin{equation}\label{eq:compare}
\Phi_\mu(\boldsymbol{x},\boldsymbol{y})\ge f(\boldsymbol{x},\boldsymbol{y}(\boldsymbol{x}))+(\mu\eta-\beta)\|\boldsymbol{y}-\boldsymbol{y}(\boldsymbol{x})\| .
\end{equation}

(a) Recall that $\boldsymbol{y}(\cdot)$ is continuous. Let $(\bar{\boldsymbol{x}},\boldsymbol{y}(\bar{\boldsymbol{x}}))$ be a local minimizer of \eqref{eq:P}. For $\boldsymbol{x}\in X$ near $\bar{\boldsymbol{x}}$ the point $(\boldsymbol{x},\boldsymbol{y}(\boldsymbol{x}))$ is close to $(\bar{\boldsymbol{x}},\boldsymbol{y}(\bar{\boldsymbol{x}}))$, so \eqref{eq:compare} gives 
\[\Phi_\mu(\boldsymbol{x},\boldsymbol{y})\ge f(\boldsymbol{x},\boldsymbol{y}(\boldsymbol{x}))\ge f(\bar{\boldsymbol{x}},\boldsymbol{y}(\bar{\boldsymbol{x}}))=\Phi_\mu(\bar{\boldsymbol{x}},\boldsymbol{y}(\bar{\boldsymbol{x}})) \quad \text{for all } \boldsymbol{y}\in Y.\]

(b)--(d) Let $(\bar{\boldsymbol{x}},\bar{\boldsymbol{y}})$ be a local minimizer of \eqref{eq:Pmu} and suppose that $\bar{\boldsymbol{y}}\ne \boldsymbol{y}(\bar{\boldsymbol{x}})$. Let $\boldsymbol{w}$ be the point of Lemma~\ref{lem:newton}. If $F(\bar{\boldsymbol{x}},\cdot)$ is affine, then $\boldsymbol{w}=\boldsymbol{y}(\bar{\boldsymbol{x}})$, and we replace $\rho$ by $1$ below. In case (d) we replace it by $\kappa$. Then $\boldsymbol{w}\ne\bar{\boldsymbol{y}}$, since $G(\bar{\boldsymbol{x}},\bar{\boldsymbol{y}})>0$, and $(0,\boldsymbol{w}-\bar{\boldsymbol{y}})$ is a feasible direction because $Y$ is convex. By Lemma~\ref{lem:newton} and \eqref{eq:H},
\begin{align*}
\Phi_\mu'((\bar{\boldsymbol{x}},\bar{\boldsymbol{y}});(0,\boldsymbol{w}-\bar{\boldsymbol{y}}))
&\le\beta\|\boldsymbol{w}-\bar{\boldsymbol{y}}\|-\mu\eta\|\bar{\boldsymbol{y}}-\boldsymbol{y}(\bar{\boldsymbol{x}})\|-\mu\nu\|\boldsymbol{w}-\bar{\boldsymbol{y}}\|^2\\
&\le\Bigl(\beta-\frac{\mu\eta}\rho\Bigr)\|\boldsymbol{w}-\bar{\boldsymbol{y}}\|-\mu\nu\|\boldsymbol{w}-\bar{\boldsymbol{y}}\|^2<0,
\end{align*}
which contradicts local minimality. So $\bar{\boldsymbol{y}}=\boldsymbol{y}(\bar{\boldsymbol{x}})$. Since $\Phi_\mu=f$ on the feasible set of \eqref{eq:P}, $(\bar{\boldsymbol{x}},\bar{\boldsymbol{y}})$ is a local minimizer of \eqref{eq:P}. The converse is (a).

Finally, \eqref{eq:Pmu} has a global minimizer by compactness, every global minimizer of \eqref{eq:Pmu} is a local one and hence feasible for \eqref{eq:P}, and $\Phi_\mu=f$ on the feasible set of \eqref{eq:P}. So the global minimizers coincide as well.
\end{proof}

Local algorithms usually return stationary points, and the same thresholds apply to them. We call $\boldsymbol{p}\in X\times Y$ stationary for \eqref{eq:Pmu} if $\Phi_\mu'(\boldsymbol{p};\boldsymbol{q})\ge0$ for every $\boldsymbol{q}$ in the tangent cone of $X\times Y$ at $\boldsymbol{p}$. Since $G$ is a maximum of finitely many continuously differentiable functions, it is Hadamard directionally differentiable and Clarke regular, and this condition is equivalent to Clarke stationarity. A feasible point $\boldsymbol{p}$ is stationary for \eqref{eq:P} if $\langle\nabla f(\boldsymbol{p}),\boldsymbol{q}\rangle\ge0$ for every $\boldsymbol{q}$ in the Bouligand tangent cone at $\boldsymbol{p}$ of the feasible set of \eqref{eq:P}, which is the graph of $\boldsymbol{y}(\cdot)$ on $X$.

\begin{corollary}\label{cor:stationary}
Under the assumptions of Theorem~\ref{thm:repair}(b), (c) or (d), \eqref{eq:P} and \eqref{eq:Pmu} have the same stationary points.
\end{corollary}

\begin{proof}
The proof of Theorem~\ref{thm:repair} gives a feasible direction of descent at every infeasible point, so stationary points of \eqref{eq:Pmu} are feasible for \eqref{eq:P}. Let $\boldsymbol{p}=(\boldsymbol{x},\boldsymbol{y}(\boldsymbol{x}))$. As $G$ vanishes on the graph of $\boldsymbol{y}(\cdot)$, $G'(\boldsymbol{p};\boldsymbol{q})=0$ for every $\boldsymbol{q}$ tangent to the graph. Hence, if $\boldsymbol{p}$ is stationary for \eqref{eq:Pmu}, it is stationary for \eqref{eq:P}.

Conversely, let $\boldsymbol{p}$ be stationary for \eqref{eq:P}, and let $\boldsymbol{q}=(\boldsymbol{h},\boldsymbol{k})$ be tangent to $X\times Y$ at $\boldsymbol{p}$. Take $t_j\downarrow0$ and $(\boldsymbol{h}_j,\boldsymbol{k}_j)\to\boldsymbol{q}$ with $\boldsymbol{p}+t_j(\boldsymbol{h}_j,\boldsymbol{k}_j)\in X\times Y$. By strong monotonicity, and because $F$ is Lipschitz in $\boldsymbol{x}$ on $X\times Y$, the map $\boldsymbol{y}(\cdot)$ is Lipschitz on $X$. Along a subsequence, $(\boldsymbol{y}(\boldsymbol{x}+t_j\boldsymbol{h}_j)-\boldsymbol{y}(\boldsymbol{x}))/t_j$ therefore converges to some $\boldsymbol{k}'$, and $(\boldsymbol{h},\boldsymbol{k}')$ is tangent to the graph. By \eqref{eq:H},
\[
G'(\boldsymbol{p};\boldsymbol{q})=\lim_{j\to\infty}\frac{G(\boldsymbol{p}+t_j(\boldsymbol{h}_j,\boldsymbol{k}_j))}{t_j}\ge\eta\,\|\boldsymbol{k}-\boldsymbol{k}'\| .
\]
Since $\mu\eta\ge\beta$, it follows that
\[
\Phi_\mu'(\boldsymbol{p};\boldsymbol{q})\ge\langle\nabla f(\boldsymbol{p}),(\boldsymbol{h},\boldsymbol{k}')\rangle+(\mu\eta-\beta)\|\boldsymbol{k}-\boldsymbol{k}'\|\ge0 .
\]
\end{proof}

In Example~\ref{ex:one}, \eqref{eq:H} fails because $G(1,y)/y=y\to0$ as $y\downarrow0$. In Example~\ref{ex:two}, $\beta=1$ and the largest constant in \eqref{eq:H} is $\eta=\varepsilon$. There the equivalence of local minimizers fails for $\frac12<\mu<1/\varepsilon=\beta/\eta$, so the threshold in Theorem~\ref{thm:repair}\ref{it:affine} cannot be lowered.

The proof of Theorem~\ref{thm:repair}(a) uses \eqref{eq:H} only for $\boldsymbol{x}$ near $\bar{\boldsymbol{x}}$, and the argument in (b) that excludes an infeasible local minimizer $(\bar{\boldsymbol{x}},\bar{\boldsymbol{y}})$ uses it only at $\bar{\boldsymbol{x}}$. This gives a local version of Corollary~1 of \cite{MarcotteZhu1996} under its original hypotheses. If the lower-level problem is geometrically stable at $\boldsymbol{x}^*$, then Lemma~\ref{lem:error} provides a relatively open neighbourhood $U$ of $\boldsymbol{x}^*$ in $X$ and a constant $\eta>0$ for which the inequality in \eqref{eq:H} holds on $U\times Y$. For every $\mu>0$ with $\mu\ge\rho\beta/\eta$, a point of $U\times Y$ is then a local minimizer of \eqref{eq:Pmu} if and only if it is a local minimizer of \eqref{eq:P}.

For an infeasible local minimizer $(\bar{\boldsymbol{x}},\bar{\boldsymbol{y}})$ of \eqref{eq:Pmu}, let $\eta(\bar{\boldsymbol{x}})\ge0$ be the largest constant for which the inequality in \eqref{eq:H} holds at $\boldsymbol{x}=\bar{\boldsymbol{x}}$ for all $\boldsymbol{y}\in Y$. Then $\mu\,\eta(\bar{\boldsymbol{x}})\le\rho\beta$. Along any sequence of infeasible local minimizers with $\mu\to\infty$, the constants $\eta(\bar{\boldsymbol{x}})$ therefore tend to zero.

Infeasible local minimizers are nevertheless close to the feasible set, even if \eqref{eq:H} fails. Let $(\bar{\boldsymbol{x}},\bar{\boldsymbol{y}})$ be a local minimizer of \eqref{eq:Pmu} for some $\mu>0$, and put $t=\|\boldsymbol{w}-\bar{\boldsymbol{y}}\|$ with $\boldsymbol{w}$ from Lemma~\ref{lem:newton}. Local minimality and the lemma give $0\le\beta t-\mu G(\bar{\boldsymbol{x}},\bar{\boldsymbol{y}})-\mu\nu t^2$. We maximize $\beta t-\mu\nu t^2$ over $t$ and use \eqref{eq:quad}. Hence
\begin{equation}\label{eq:distance}
G(\bar{\boldsymbol{x}},\bar{\boldsymbol{y}})\le\frac{\beta^2}{4\nu\mu^2},\qquad \|\bar{\boldsymbol{y}}-\boldsymbol{y}(\bar{\boldsymbol{x}})\|\le\frac{\beta}{2\nu\mu}.
\end{equation}
Both bounds in \eqref{eq:distance} are attained at the infeasible minimizers of Example~\ref{ex:one}, where $\beta=\nu=1$. In Example~\ref{ex:max} the gap tends to zero along local minimizers of \eqref{eq:Pmu} that converge to a strict local maximizer. A small gap at a computed local solution therefore does not imply that the point is close to a local minimizer of \eqref{eq:P}.

\section{The factor in the nonlinear case}\label{sec:nonlinear}

By \eqref{eq:compare}, $\mu>\beta/\eta$ is sufficient for exactness with respect to global solutions, as in the global part of \cite[Thm.~2.6]{YeZhuZhu1997}, and by Theorem~\ref{thm:repair}(a) it preserves the local minimizers of \eqref{eq:P}. In the affine case it also excludes infeasible local minimizers. The next example shows that for nonlinear $F$ it does not, and that the factor $\kappa$ in Theorem~\ref{thm:repair}(d) is the best possible.

\begin{example}\label{ex:three}
Let $\kappa>1$, $1\le c<\kappa$, $r>\max\{2,\,c(\kappa+1)/(\kappa-c)\}$ and $\delta=1/(8r)$. Let $X=[-1,1]$, $Y=[-r,r]$, $f(x,y)=x^2-y$ and
\[
F(x,y):=F(y)=\int_0^y\varphi(s)\,ds,\qquad \varphi(s)=1-\Bigl(1-\frac1\kappa\Bigr)\max\Bigl\{0,\,1-\frac{|s-1|}\delta\Bigr\} .
\]
Since $1/\kappa\le\varphi\le1$ and both values are attained, \eqref{eq:mono} holds with the best constants $L=1$ and $\nu=1/\kappa$, and $L/\nu=\kappa$. Moreover, $y(x)=0$ for every $x$, because $F(0)=0$. This point lies in the interior of $Y$, so the lower-level problem is geometrically stable for every $x\in X$. The only local minimizer of \eqref{eq:P} is $(0,0)$, and $\beta=1$. The gap does not depend on $x$, and we write $G(y)=(r+|y|)\,|F(y)|$.

\emph{Error bound.} The largest constant in \eqref{eq:H} is $\eta=r$. Indeed, $G(y)=(r+|y|)|y|$ for $y\le1-\delta$, so $G(y)/|y|\to r$ as $y\to0$. For $y\ge1-\delta$ we have $0\le y-F(y)\le\delta$ and
\[
(r+y)\bigl(y-F(y)\bigr)\le2r\delta=\tfrac14<(1-\delta)^2\le y^2 ,
\]
which gives $G(y)\ge(r+y)y-y^2=ry$.

\emph{An infeasible local minimizer.} For $y>0$, $G'(y)=F(y)+(r+y)\varphi(y)$. Hence
\[
G'(1)\le1+\frac{r+1}\kappa,\qquad G'(1+\delta)>r .
\]
Our choice of $r$ gives \mbox{$r/G'(1)>c$}. We can therefore choose $\mu$ with \mbox{$c/r<\mu<1/G'(1)$}. The derivative of $-y+\mu G(y)$ is negative at $y=1$ and positive at $y=1+\delta$, and it is increasing between these points because $F$ and $\varphi$ are. So $-y+\mu G(y)$ has a strict local minimizer $\bar y\in(1,1+\delta)$, and $(0,\bar y)$ is an infeasible strict local minimizer of \eqref{eq:Pmu}. Since $\mu>\beta/\eta$, the unique global minimizer of \eqref{eq:Pmu} is nevertheless $(0,0)$.

Since $\beta=1$ and $\eta=r$, the chosen parameter satisfies $\mu>c\,\beta/\eta$. As $c$ can be arbitrarily close to $\kappa$, no factor smaller than $\kappa$ is sufficient in Theorem~\ref{thm:repair}(d).
\end{example}

Since $\kappa$ is arbitrary in Example~\ref{ex:three}, no fixed multiple of $\beta/\eta$ is sufficient for all problems that satisfy \eqref{eq:mono} and \eqref{eq:H}, even if the lower level does not depend on $\boldsymbol{x}$. For general operators, without a symmetry assumption, the best factor that depends only on $\kappa$ lies between $\kappa$ and $\kappa+\sqrt{\kappa^2-1}<2\kappa$. Its exact value remains open.

\section{The square root of the gap}\label{sec:root}

Theorem~\ref{thm:repair} requires the error bound \eqref{eq:H}, which fails in Example~\ref{ex:one}, and its threshold is large when $\eta$ is small. Both difficulties disappear for the problem
\begin{equation}\tag{R$_\mu$}\label{eq:Rmu}
\min\ f(\boldsymbol{x},\boldsymbol{y})+\mu\sqrt{G(\boldsymbol{x},\boldsymbol{y})}\quad\text{subject to }(\boldsymbol{x},\boldsymbol{y})\in X\times Y .
\end{equation}
By \eqref{eq:quad}, we have
\begin{equation}\label{eq:rootbound}
\sqrt{G(\boldsymbol{x},\boldsymbol{y})}\ge\sqrt\nu\,\|\boldsymbol{y}-\boldsymbol{y}(\boldsymbol{x})\|\qquad\text{for all }(\boldsymbol{x},\boldsymbol{y})\in X\times Y,
\end{equation}
without any stability assumption. This error bound is due to Ye, Zhu and Zhu \cite[Prop.~3.12]{YeZhuZhu1997}, and it gives exactness for global solutions by \cite[Thm.~2.6]{YeZhuZhu1997}. The additional point is that the Newton direction gives a uniform rate of decrease of $\sqrt G$ at every infeasible point. This excludes all infeasible local minimizers, with the same bound on the penalty parameter.

\begin{theorem}\label{thm:root}
Let \eqref{eq:mono} hold and let $\mu>\beta/\sqrt\nu$. Then \eqref{eq:P} and \eqref{eq:Rmu} have the same local and the same global minimizers.
\end{theorem}

\begin{proof}
Let $(\boldsymbol{x},\boldsymbol{y})\in X\times Y$ be infeasible for \eqref{eq:P}. Then $G(\boldsymbol{x},\boldsymbol{y})>0$, and the point $\boldsymbol{w}$ of Lemma~\ref{lem:newton} differs from $\boldsymbol{y}$, since otherwise \eqref{eq:lin} would give $\boldsymbol{y}=\boldsymbol{y}(\boldsymbol{x})$. Put $\boldsymbol{d}=\boldsymbol{w}-\boldsymbol{y}$. By Lemma~\ref{lem:newton} and the inequality between the arithmetic and geometric means,
\begin{equation}\label{eq:rootdescent}
(\sqrt G)'((\boldsymbol{x},\boldsymbol{y});(0,\boldsymbol{d}))\le-\frac{G(\boldsymbol{x},\boldsymbol{y})+\nu\|\boldsymbol{d}\|^2}{2\sqrt{G(\boldsymbol{x},\boldsymbol{y})}}\le-\sqrt\nu\,\|\boldsymbol{d}\| .
\end{equation}
The directional derivative of $f+\mu\sqrt G$ along the feasible direction $(0,\boldsymbol{d})$ is therefore at most $(\beta-\mu\sqrt\nu)\|\boldsymbol{d}\|<0$. Hence every local minimizer of \eqref{eq:Rmu} is feasible for \eqref{eq:P}, and it is a local minimizer of \eqref{eq:P} because $G$ vanishes on the feasible set.

Conversely, the mean value theorem and \eqref{eq:rootbound} give
\[
f(\boldsymbol{x},\boldsymbol{y})+\mu\sqrt{G(\boldsymbol{x},\boldsymbol{y})}\ge f(\boldsymbol{x},\boldsymbol{y}(\boldsymbol{x}))+(\mu\sqrt\nu-\beta)\|\boldsymbol{y}-\boldsymbol{y}(\boldsymbol{x})\|\ge f(\boldsymbol{x},\boldsymbol{y}(\boldsymbol{x})) .
\]
The rest of the proof is the same as for Theorem~\ref{thm:repair}(a) and for the global minimizers in Theorem~\ref{thm:repair}(b).
\end{proof}

Inequality \eqref{eq:rootdescent} also applies to approximate stationary points. If the directional derivatives of $f+\mu\sqrt G$ at an infeasible point were at least $-\varepsilon\|\boldsymbol{q}\|$ for every tangent direction $\boldsymbol{q}$, then $\varepsilon\ge\mu\sqrt\nu-\beta$. Thus a point that is stationary for \eqref{eq:Rmu} up to a tolerance $\varepsilon<\mu\sqrt\nu-\beta$ is feasible for \eqref{eq:P}.

Inequality \eqref{eq:rootdescent} is a uniform decrease condition of the kind considered in \cite{ScholtesStohr1999,Dolgopolik2016}. For the gap of a strongly monotone variational inequality, Theorem~\ref{thm:root} thus gives a sufficient condition for a root-type penalty to have no additional local minimizers, as sought in a more general setting by Luo, Pang, Ralph and Wu \cite[p.~28]{LuoPangRalphWu1996}.

The threshold in Theorem~\ref{thm:root} is sharp, and the strict inequality is needed. In Example~\ref{ex:one} we have $\beta=\nu=1$ and $\sqrt{G(1+a,y)}=\sqrt{y^2+a^2y}\ge y$, with equality for $a=0$. Hence, for $|a|\le1$,
\[
f(1+a,y)+\mu\sqrt{G(1+a,y)}\ge a^2(1-a)-(1-\mu)y .
\]
If $0<\mu<1$, the infeasible point $(1,1)$ is a local minimizer of \eqref{eq:Rmu}, and if \mbox{$\mu=1$}, every point $(1,y)$ with $0<y<1$ is one. For $\mu>1$, the infeasible minimizers of Examples~\ref{ex:one} and~\ref{ex:max} disappear, although \eqref{eq:H} fails there. In Example~\ref{ex:two}, Theorem~\ref{thm:root} gives the same sufficient bound $\mu>1$ for every $\varepsilon$, whereas the gap function requires $\mu\ge1/\varepsilon$ for the local minimizers to coincide. On the other hand, $\sqrt G$ is in general not Lipschitz near feasible points. At the global solution $(3,0)$ of Example~\ref{ex:one}, for instance, $\sqrt{G(3,y)}=\sqrt{y^2+4y}$. When \eqref{eq:H} holds and the resulting penalty parameter is moderate, the gap function has the advantage of local Lipschitz continuity.

\section*{Statements and Declarations}
\noindent\textbf{Funding.} No funding was received for this work.

\noindent\textbf{Competing interests.} The author declares no competing interests.

\noindent\textbf{Availability of data and materials.} No datasets were generated or analysed for this study.

\end{document}